\documentclass[aap,preprint]{imsart}
\RequirePackage{amsthm,amsmath,amsfonts,amssymb}
\RequirePackage[numbers]{natbib}
\startlocaldefs
\theoremstyle{plain}
\newtheorem{theorem}{Theorem}
\newtheorem{lemma}{Lemma}
\newtheorem{corollary}{Corollary}
\newtheorem{proposition}{Proposition}
\newcommand{\E}{\mathbb E}
\newcommand{\ind}{\mathbf 1}
\newcommand{\KL}{\operatorname{KL}}

\endlocaldefs
\begin{document}
\hyphenation{different equiprobable scales masses small two scale Lemma bracket locations construct}
\begin{frontmatter}
\title{Where curvature matters in adaptive estimation of nested expectations}
\runtitle{Curvature and adaptive nested estimation}
\runauthor{S. P. Nguyen}
\begin{aug}
\author[A]{\fnms{Son P.}~\snm{Nguyen}\ead[label=e1]{sonnp.3393@ueh.edu.vn}}
\address[A]{School of Mathematics and Statistics, University of Economics Ho Chi Minh City\printead[presep={,\ }]{e1}}
\end{aug}
\begin{abstract}
In nested simulation, a scenario can be sampled repeatedly to estimate its conditional mean. We study how to allocate observations across scenarios when estimating a measure of dispersion. The target is the mean payoff plus the smallest expected convex penalty for deviations of the conditional mean from a common reference level. We show that the largest change in slope over intervals of each length does not determine the optimal adaptive cost. We construct two continuously differentiable convex penalties with identical curvature concentration functions. Their adaptive minimax costs at fixed confidence and interval width $d$ are of orders $d^{-2}$ and $d^{-2}\log\log(1/d)$. Prescribing all replication counts in advance raises both costs to order $d^{-2}[\log\log(1/d)]^2$. The difference arises from the locations of the intervals with large slope changes across scales. We derive lower bounds for general convex penalties and obtain exact criteria for unbiased estimation from a single coin for the two families.
\end{abstract}
\end{frontmatter}

\section{Introduction}
Suppose that a randomly selected project yields a payoff of either zero or one. In one population every project succeeds with probability $1/2$. In a second population half the projects always succeed and the others always fail. If each independently sampled project is observed only once, the resulting payoffs have the same joint law in both populations. A second observation from the same project reveals the difference between the two laws. The two outcomes disagree with probability $1/2$ in the first population and agree almost surely in the second.

The example illustrates an allocation problem in nested simulation. Sampling more projects improves our knowledge of the population, whereas repeated observations reveal how individual success probabilities vary. If we can choose which projects to revisit after observing their first outcomes, how much can we reduce the cost of estimating this variation?

Let $Y$ be the conditional mean payoff of a randomly chosen project. We measure dispersion by the minimum, over reference levels $t$, of $\E h(Y-t)$ for a known convex penalty $h$. Absolute loss gives the mean absolute deviation from a median. Squared loss gives the variance, which in the example is zero in the first population and $1/4$ in the second. Adding $\E Y$ to the dispersion gives the familiar optimized value $\inf_t\{t+\E\ell(Y-t)\}$ with $\ell(x)=x+h(x)$. Our goal is to estimate this value. The reference level is unknown, but the procedure need never report it.

For a differentiable penalty, consider the largest change in slope over an interval of length $u$. This quantity measures how rapidly the penalty can depart from a linear approximation at resolution $u$. Varying $u$ gives a profile of the curvature. The profile records the size of each maximum and discards the location where it occurs.

\emph{Two continuously differentiable convex penalties can have identical curvature profiles at every resolution and different minimax costs under adaptive sampling.} In our construction, both curvature measures have densities supported strictly inside the domain. For the first penalty, large changes in slope occur in spatially separated regions. A preliminary estimate can identify the region that merits closer examination. The second penalty retains the separated regions and concentrates curvature at the origin over a sequence of decreasing scales. A single conditional mean can then require close examination at many resolutions.

At fixed confidence, the first penalty admits the ordinary mean estimation rate $d^{-2}$ for an interval of width $d$. The second incurs an additional factor of order $\log\log(1/d)$. If all replication counts must be fixed before observing any payoffs, both penalties incur the square of this factor. Theorem~\ref{main} gives these comparisons for a family of profiles.

The lower bounds explain why the order of the sampling decisions matters. For adaptive sampling, we combine perturbations at several scales around a single point. For preassigned sampling, we may choose a different point for each range of replication counts. The resulting experiments have different payoff laws, yet a preassigned procedure must use the same distribution of replication counts in all of them. We show that counts informative in one experiment supply little information in most of the others. This allows us to add the sampling requirements across experiments.

\subsection{Relation to earlier work}
Nested simulation arises in risk measurement, including threshold probabilities and expected shortfall \cite{giles,crepey}. Adaptive multilevel sampling can concentrate effort near a decision boundary \cite{giles}. Randomized multilevel differences also give unbiased estimates under suitable smoothness and moment conditions \cite{syed}. In a related statistical experiment, Wang et al.~\cite{bandit} study functionals of the distribution of arm means and compare online and offline sampling. Lee and Valiant \cite{lee} develop the reduction from interleaved coin experiments to individual streams that underlies our lower bounds.

Two preprints by Dewasurendra are particularly close to the present problem. Theorem 1 and the convex-function discussion on page 6 of \cite{adaptivity} treat the absolute value, convex Lipschitz classes and fixed interior derivative jumps. The proof already samples a knot from the curvature measure. Appendix A, Theorem 6 of that paper covers nonconstant bounded-variation quantile weights and includes a search for a threshold with small objective excess.

Theorems 2 and 4--6 of \cite{price} give the fixed-function upper bounds and matching kink lower bounds in the preassigned and adaptive models. The multiscale drift alternatives, likelihood cancellation and screening by distance to a kink are central precedents for the arguments below.

These results motivate a finer question about individual penalties whose derivatives are continuous. One might ask whether the unknown reference level brings our examples within the scope of the weighted quantile results. A two-point distribution rules out this possibility. On an equally weighted pair of means $0,b$ any fixed weighted quantile integral is linear in $b$. For either penalty constructed below the optimized dispersion is positive for every $0<b\le1$, since its zero set is a singleton, but is $o(b)$ as $b\downarrow0$ by taking threshold zero and using $h'(0)=0$. The optimized value therefore cannot be such an integral. Section~\ref{coin} also shows that the rate separation persists when the reference level is known.

\subsection{Outline}
Sections \ref{model} and \ref{profiles} state the comparison and construct the penalties. Sections \ref{tools}--\ref{eval} establish the upper bounds in two steps. We first locate a threshold whose objective value is nearly optimal and then estimate that value on fresh scenarios. Sections \ref{information} and \ref{low} give the matching information bounds. Sections \ref{general} and \ref{preassigned} examine which parts of the argument extend to arbitrary convex penalties. Section~\ref{coin} returns to the two families and asks when a single coin suffices for unbiased estimation with uniformly bounded variance and expected work.

All costs count simulated payoffs. The procedures establish asymptotic rates. Their constants can be large, and the results imply no practical speed advantage.

\section{Sampling rules and main result}\label{model}
We may draw independent scenario labels $Z$ at no cost and revisit any previously drawn label. Each visit costs one unit and produces a fresh observation of $X\in[0,1]$ from its conditional law given the label. Write $Y=\E[X\mid Z]$. All laws are allowed, including arbitrarily large finite populations with uniform label probabilities. For a known convex $1$-Lipschitz penalty on $[-1,1]$ with $h(0)=\min h=0$, estimate
\[
 V_h=\E Y+\min_{0\le t\le1}\E h(Y-t).
\]
A procedure is valid if it terminates almost surely and returns an interval of width at most $d$ that covers $V_h$ with probability at least $1-\alpha$ under every admissible law. Throughout, $0<d<1$ and $0<\alpha\le1/4$. We distinguish two sampling rules.
\begin{itemize}
\item Under \emph{adaptive sampling} ($\mathsf A$), the procedure may use observed payoffs to decide which label to visit next and when to stop.
\item Under \emph{preassignment} ($\mathsf O$), the procedure chooses the entire list of paid visits using only the free labels and private randomness before seeing any payoff. Every entry in the list counts toward the cost.
\end{itemize}
In either class, integration of known functions against known measures is free.

For $b\in\{\mathsf A,\mathsf O\}$, let $C_b(h)$ be the infimum, over valid procedures in class $b$, of the worst expected number of visits. Let $C_b^{\rm cap}(h)$ be the smallest uniform deterministic budget sufficient for a valid procedure in that class. We suppress the dependence on $d$ and $\alpha$. Constants in the rate comparisons are independent of both parameters. All logarithms are natural unless a base is displayed.

\subsection{Curvature at different resolutions}
Write $\mu=h''$ for the distributional second derivative on $(-1,1)$, extended by zero. Its concentration function is
\[
 M_h(u)=\sup_x\mu([x,x+u]).
\]
When $h$ is continuously differentiable, this is the largest increase of $h'$ over a distance $u$, with the derivative extended constantly beyond the endpoints.

The construction uses intervals of length $\delta_i$ carrying curvature mass of order $q_i$. The index $L_i$ measures the resolution needed to distinguish locations within such an interval. The quantity $A_i$ below combines the number of scales in a block with the square of its characteristic mass.

Let $L_i=64\cdot4^{i-1}$, $\delta_i=2^{-L_i}$, $q_1=1$ and
\[
 \tfrac14\le q_{i+1}/q_i\le\tfrac34,\quad
 J=\lceil\log_2(1/d)\rceil,\quad B=d^{-2}\log(1/\alpha),\quad
 A_i=L_i q_i^2 .
\]
The factor $B$ is the cost scale for estimating an ordinary bounded mean. The table includes only indices $i$ for which $L_i\le J$.

\begin{theorem}\label{main}
For every such sequence there are two fixed $C^1$ convex penalties $h_S,h_C$ with $h'(0)=0$, zero set $\{0\}$, and absolutely continuous curvature supported in $[-1/4,1/4]$, with
\[
 M_{h_S}(u)=M_{h_C}(u)\qquad (0<u\le2).
\]
Both expected and capped costs divided by $B$ have the following orders as $d\downarrow0$, uniformly for $0<\alpha\le1/4$.
\begin{center}
\begin{tabular}{lll}
\hline
 & Adaptive & Preassigned\\\hline
Separated $h_S$ & $1+\max_i A_i$ & $1+\sum_i i A_i$\\
Centered $h_C$ & $1+\sum_i A_i$ & $1+\sum_i i A_i$\\\hline
\end{tabular}
\end{center}
\end{theorem}

\subsection{Reading the rate comparison}
The difference between the two adaptive costs is the difference between a maximum and a sum. To see its effect, take $q_i=2^{1-i}$. Then $A_i=64$ for every $i$. For $J\ge64$ there are
\[
 K=1+\lfloor\log_4(J/64)\rfloor
\]
indices in the table. The largest $A_i$ is constant, their sum grows linearly in $K$, and the weighted sum $\sum_{i\le K}iA_i$ grows quadratically. Since $K\asymp\log\log(1/d)$ as $d\downarrow0$, these are the rates stated in the introduction.

A smaller change in slope at each scale leads to a different comparison. For $q_i=2^{1-i}/\sqrt i$ we have $A_i=64/i$, so the three multipliers have orders $1$, $\log(eK)$ and $K$, respectively. In general the separated adaptive cost is parametric precisely for bounded $A_i$, the centered adaptive cost for summable $A_i$, and either preassigned cost for summable $iA_i$.

The construction changes an interior cluster while preserving all maximum interval masses. In particular boundedness of $\sum_{j\ge1} M_h(2^{-j})^2$ is unnecessary for parametric adaptive cost even when boundary effects are excluded. Indeed for $q_i=2^{1-i}$ the separated example has $M_h(2^{-j})\asymp j^{-1/2}$ for large $j$. The normalized losses $x+h(x)$ are increasing. The result concerns an explicit family and does not classify all convex penalties.

\section{Constructing equal profiles}\label{profiles}
The construction has two parts. First we prescribe a profile $T$ that a single mixture at the origin can realize at every small scale. We then reproduce each segment of $T$ at a separate location. These separate components are common to both penalties. They allow us to replace the mixture at the origin by a uniform density without changing the profile.

Write $U_c(w)$ for the uniform probability on the interval of length $w$ centered at $c$. First work without the common scaling. Define
\[
 T(u)=\sum_{i\ge1}(q_i-q_{i+1})\min(1,u/\delta_i),\qquad
 D_i=\sum_{k\le i}(q_k-q_{k+1})/\delta_k .
\]
At zero put $U_0(\delta_1)$ for $S$, and $\sum_i(q_i-q_{i+1})U_0(\delta_i)$ for $C$. In \emph{both} measures include, at every $c_i=1/8+2^{-i-4}$, the measure
\[
 \nu_i=D_i\delta_i U_{c_i}(\delta_i)+q_{i+1}U_{c_i}(\delta_{i+1}).
\]
Finally include uniform mass one on $[3/16,7/32]$ in both.

Divide everything by $16$ and integrate twice with $h(0)=h'(0)=0$. Since $D_i\delta_i\le 2q_i$ (sum the earlier contributions using $q_k/q_i\le4^{i-k}$ and $L_{k+1}-L_k\ge192$), the total before scaling is at most $2+3\sum q_i\le14$. The claimed regularity and normalization follow. The density given by the centered mixture is finite away from zero and tends to infinity at zero.

\begin{lemma}
The maximum masses agree. For $0<u\le\delta_1$ their common value before scaling is $T(u)$.
\end{lemma}
\begin{proof}
For an isolated cluster its central interval maximizes mass by symmetry and monotonicity.

For $\nu_i$ the maximum equals $T(u)$ throughout $[\delta_{i+1},\delta_i]$, is constant above that range, and follows the chord from zero below it. Concavity of $T$ proves domination throughout. The central uniform and rightmost uniform pieces also satisfy the bound because $T(u)\ge\min(1,u/\delta_1)$.

A small interval meeting several $\nu_i$ has smallest index $k$ among them and length at least $2^{-k-6}$ by the center spacings and widths. Thus $k\ge58$ if $u\le\delta_1$. Its mass is at most $12(3/4)^{k-1}$. For the first $i$ with $L_i\ge k+6$, $T(u)\ge q_i\ge 64/L_i\ge16/(k+6)$, larger than that tail bound for $k\ge58$. No small interval meets both a cluster and the zero or rightmost component. This proves the small-length claim.

It remains to consider $u>\delta_1$. For these lengths an interval containing the whole zero component or missing it has unchanged mass. An interval meeting only that component is dominated by a full copy of mass one. If it cuts that component and reaches a cluster, its length exceeds $1/9$. If it misses the rightmost uniform piece it is dominated by an interval covering all the clusters and that piece, whose joint span is below $1/9$.

If it reaches the rightmost piece, move the left endpoint to $-\delta_1/2$, translating the interval left. The right endpoint remains past all clusters. The mass lost is at most 32 times the shift. The added density on the zero component is at least $(1-q_2)/\delta_1>32$ in either construction. Thus a common full-component interval dominates it. This proves equality at every length.
\end{proof}

\section{Estimation at a single scenario}\label{tools}
Both stages of the upper bound require estimates of functions of a conditional mean. During the search we estimate a smoothed derivative. Once the threshold has been chosen, we estimate the objective itself. In both stages, the function to be estimated may vanish except on a small set. We first describe how to exploit this support restriction at a single scenario, then explain how to combine the resulting estimates. The constant $C$ may change from line to line.

\textit{Removing the affine part.} Extend each penalty outside $[-1,1]$ by its endpoint tangents. For a symmetric uniform component about $c$, its twice integrated form, modulo an affine term, is a function $g(x-c)$ with $g(0)=g'(0)=0$. For mass $a$ and width $\delta$,
\[
 g'(x)=a\,\operatorname{sgn}(x)\min(|x|/\delta,1/2).
\]
The affine terms, obtained by matching the value and slope at zero, have bounded total coefficients and require only a mean estimate. The same centered representation is used for sums at a common center. The fixed rightmost component is treated at its own midpoint. In each estimation step we subtract the known affine terms analytically and add their expectations using a separate estimate of $\E Y$.

\subsection{Unbiased estimation of a smooth function}
We call a randomized estimate based on observations at one label a \emph{row}. Fix the label and write $y$ for its conditional mean. Our aim is to estimate $F(y)$ without bias. The scale $s$ below determines the precision needed for the sample mean, while $\rho$ controls the second moment when $y$ lies far from the support of $F$.

Suppose $F$ is supported on a closed set $D$ and its sup norm, first derivative and Lipschitz constant of the derivative are bounded by $b$ times $C(1,s^{-1},s^{-2})$ respectively, $0<s\le1$. A single-label unbiased estimate has conditional second moment at most
\[
 C b^2(\ind_{D^+}(y)+\rho),\quad D^+=\{y:\operatorname{dist}(y,D)\le s/2\},\qquad 0<\rho\le1/2.
\]
Preassignment costs $O(s^{-2}\log(e/\rho))$ in expectation, with count distribution depending only on $s,\rho$. Adaptive cost given $Y=y$ is at most $Cs^{-2}(1+\log(e/\rho)\ind_{D^+}(y))$.

\textit{Preassigned construction.} Start with $F$ applied to a base mean of size $m=\lceil C_0 2^p/s^2\rceil$ with $p=\lceil\log_2\log(e/\rho)\rceil$. Add an independent antithetic difference at random level $k\ge1$ divided by its probability proportional to $2^{-3k/2}$. The difference is $F$ of a pooled mean of size $2^k m$ minus the average of $F$ at its two half means. Taylor cancellation and fourth moments bound its second moment by $Cb^2 2^{-2k}$. The expectations telescope to $F(y)$ because the sample means converge to $y$. The level probabilities make both the expected cost and the second moment finite. Indeed, after removing the factors $m$ and $Cb^2$, respectively, the two bounds involve the same series $\sum_{k\ge1}2^{-k/2}$.

\textit{Adaptive construction.} Before computing this estimate, draw independent pilot samples of sizes $\lceil C_0 2^r/s^2\rceil$, $0\le r<p$. Continue surely within $.4s$ of $D$, otherwise with probability $1/4$. Return zero on rejection and divide by the product of continuation probabilities on survival.

\textit{Second moment and cost.} Within $.3s$ of $D$ the expected inverse product is bounded by $\prod_{r\ge0}(1+6e^{-.02 C_0 2^r})$. Farther away, any nonzero term requires deviation at least $.3s$ in a mean. Hoeffding bounds its probability at level $k$ by $6e^{-c C_0 2^{p+k}}$ including the base at $k=0$. Summing after division by the level probabilities absorbs $4^p$ and gives $O(\rho)$ for large $C_0$. Outside $D^+$ the continuation probabilities average at most $1/3$, giving the asserted cost. In particular with preassignment and $\rho=1/2$ the second moment at distance $R\ge s$ is at most $Cb^2 e^{-c C_0(R/s)^2}$ by the same argument.

\subsection{A preliminary test for a separated cluster}
For a narrow cluster there are two distances of interest. A relatively inexpensive pilot can determine whether the mean is close to the cluster. Only then is it usually necessary to estimate a function that varies on the much smaller scale $s_j$. A small probability of continuing after an unfavorable pilot preserves unbiasedness.

Fix a threshold $u$. Put $s_j=2^{-j}$, $j_i=2i+24$, $R_i=2^{-i-10}$, and $\eta_j=(j+2)^{-6}$. Suppose $j\ge j_i$ and the support lies within $R_i/16$ of $u+c_i$. Take a fresh pilot on the same label of size $\lceil C R_i^{-2}\log(j+2)\rceil$. Continue surely when its mean is within $R_i/2$ of $u+c_i$, otherwise with probability $\eta_j$. Use an independent smooth row on continuation, dividing by this probability.

Within $R_i/4$ the expected inverse continuation probability is at most two by Hoeffding. Outside $R_i$ the probability of continuation is at most $2\eta_j$. Between these regions and farther out, the inverse is at most $\eta_j^{-1}$.

In particular, no pilot outcome rules out continuation entirely. For search use the constant-$\rho$ preassigned smooth row inside this test. With $N_i(u)=\{|y-u-c_i|\le R_i\}$ its conditional second moment and cost are bounded by
\begin{align}
 &Cb^2(\ind_{N_i(u)}+\eta_j),\label{searchrow}\\
 &C\{R_i^{-2}\log(j+2)+s_j^{-2}(\ind_{N_i(u)}+\eta_j)\}.\nonumber
\end{align}
Indeed beyond $R_i/4$ from $u+c_i$ the distance to the support is at least $3R_i/16$, and the exponential estimate absorbs $\eta_j^{-2}$ since $R_i/s_j\ge2^{j/2+2}$.

For evaluation use the adaptive smooth row with $\rho=\eta_j^2$. The corresponding bounds are
\begin{align}
 &Cb^2(\ind_{D^+}+\eta_j),\label{evalrow}\\
 &C\{R_i^{-2}\log(j+2)+s_j^{-2}(\ind_{N_i(u)}+\eta_j+
 \log(j+2)\ind_{D^+})\}.\nonumber
\end{align}
The inverse factor is bounded in expectation near $D^+$, and farther away the $\eta_j^2$ bound suffices. The outer test acts only in class $\mathsf A$.

\subsection{Combining independent rows}
For independent copies $U_1,U_2,\ldots$ of a row $U$, let $N$ be an independent Poisson variable of mean $n>0$. Conditioning on $N$ gives
\[
 \widehat U=\frac1n\sum_{k=1}^N U_k,\qquad
 \E\widehat U=\E U,\qquad
 \operatorname{Var}(\widehat U)=\frac{\E U^2}{n}.
\]
The expected cost is $n$ times the expected cost of one row. This identity explains why the preceding bounds concern second moments and why the denominator remains fixed even if every row is rejected. Omit identically zero terms. In the formulas below multiply all Poisson means by a common sufficiently large constant to reduce variance by that factor.

In the nested experiment each row draws a fresh independent label. Within a row, observations are conditionally independent at that label. To implement the estimators, first generate the Poisson counts, then run each designated row with its own independent randomization. Infinite sums of components defining a single known function are evaluated as known integrations.

\section{Threshold search}
The first stage seeks a threshold $z$ satisfying $G(z)-\min_t G(t)\le\varepsilon$, where $G(t)=\E h(Y-t)$. The minimizer need not be unique. Moreover, a threshold far from every minimizer may still be adequate if the objective is nearly flat. We therefore base the stopping rule on bounds for the objective excess.

\subsection{A smoothed derivative}

Set $\varepsilon=c d$ for a sufficiently small absolute constant. Let $R$ equal zero on $(-\infty,0]$, $3x^2-2x^3$ on $[0,1]$ and one thereafter. We approximate the derivative by
\[
 Q_s(u)=-h'(-\infty)-\E\int R((Y-u-v)/s)\,\mu(dv),\qquad \mu=h'' .
\]
Since the ramp lies between the indicators of the two endpoint half-lines, convexity gives
\[
 G'(u)\le Q_s(u)\le G'(u+s).
\]
To estimate this proxy, telescope at fixed $u$ from width one down through dyadic widths to $s$, including a last fractional step. At resolution $r=s_j$ a difference between widths $r$ and a width in $[r,2r]$ is supported where $Y-u-v\in[0,2r]$. The integrated difference has smooth row bounds with amplitude $M_h(4r)$, by differentiation and integration of the bounded almost-everywhere second derivative. The base has constant amplitude. For the last fractional step take $r$ to be the next smaller dyadic scale, so $r\ge s/2$ and the support bound still holds.

\subsection{Search rule and reliability}
The two windows below leave room for an erroneous sign decision near a minimizer. Only a decision that discards the minimizer or returns a point of excessive objective value can harm the guarantee. This permits a constant variance multiplier at every stage.
Start with the bracket $[0,1]$. Return its current midpoint as soon as its length is at most $\varepsilon$. Otherwise, write the length as $16s$ and the midpoint as $x$. Independently estimate $Q_s(x-3s)$ and $Q_s(x+2s)$, obtaining $\widehat Q_L$ and $\widehat Q_R$. Conditional on the past, each estimate is unbiased with variance at most $\tau^2/D$, where $\tau=\varepsilon/(32s)$ and $D$ is a sufficiently large constant. Apply the first applicable rule.
\begin{enumerate}
\item If $\widehat Q_L<-\tau$, replace the left endpoint by $x-4s$.
\item Otherwise, if $\widehat Q_R>\tau$, replace the right endpoint by $x+4s$.
\item Otherwise, return $x$.
\end{enumerate}
Each update retains three quarters of the bracket. The resulting sequence of possible lengths is deterministic, even though the locations of the brackets depend on the observations.

\textit{Errors at a single stage.} Fix a minimizer $v$. While the bracket contains $v$, consider either outward derivative $D_+(r)=G'(v+r)$ or $D_-(r)=-G'(v-r)$. Since $Y\in[0,1]$ and $h$ is minimized at zero, projecting any threshold onto $[0,1]$ cannot increase $G$. Thus $v$ minimizes the extended $G$ globally, and both outward derivatives are nonnegative and nondecreasing for every $r>0$.

On the right a move losing $v$ needs $x>v+4s$ and left error at least $\tau+D_+(s)$. A return at $x>v$ with excess above $\varepsilon$ implies $\varepsilon<G(x)-G(v)\le (x-v)G'(x)\le8sG'(x)$ by convexity. Thus $G'(x)>4\tau$, which requires a right error at least $\max(4\tau,D_+(s))-\tau$. Reflection applies on the left. For either outward derivative $F$, Chebyshev's inequality therefore bounds the conditional probability of such an error by
\[
 \frac{C}{D}\left(\frac{\tau}{\tau+F(s)}\right)^2.
\]

\textit{Summing the error probabilities.} Among stages with $F(12s)>\tau/2$ use the last such scale $s_*$. At $s\ge12s_*$ the ratio is at most $2s_*/s$. The squares sum to a constant since scales shrink by $3/4$, and there are boundedly many remaining stages in this set.

It remains to consider stages with $F(12s)\le\tau/2$. A return on that side cannot have excessive loss, since the midpoint is at most $8s$ from $v$. At the first such stage with midpoint more than $4s$ on that side, both proxies have magnitude at most $\tau/2$. Continuing requires at least one of the two estimation errors to exceed $\tau/2$ in magnitude. By a union bound the probability of continuing is at most $8/D$. All subsequent errors on that side in this regime require continuation at this first opportunity. This first opportunity is determined before observing the replies. If the length stopping rule is reached while $v$ remains in the bracket, the Lipschitz bound gives excess at most $\varepsilon/2$. Thus the excess is at most $\varepsilon$ with arbitrarily high constant probability.

\subsection{Allocation}
At resolution $r=s_j$ and stage scale $s$ use mean count
\[
 n=\tau^{-2} b^2(r/s)
\]
for a term of amplitude $b$, up to the common multiplier. The variance contribution is $O(\tau^2 s/r)$ and the cost with a constant-$\rho$ row is $O(\varepsilon^{-2}b^2 s/r)$. The base term uses $r=b=1$. The constant derivative term is known.

The ratios $s/r$ sum to a constant over terms at a stage with one term per scale, and also over stages using a given $r$. For either loss the global prescription $b=M_h(4r)$ therefore costs at most
\[
 C\varepsilon^{-2}\left(1+\sum_{L_i\le J} L_i q_i^2\right).
\]
Indeed $T(C2^{-j})\le C' q_i$ on $L_i\le j<L_{i+1}$ for fixed $C$, using $D_i\delta_i\le2q_i$. A bounded number of extra terminal indices and fixed initial indices are harmless. The preassigned counts do not depend on $u$.

\textit{Improved allocation for separated curvature.} The global bound uses the largest amplitude at each resolution. For $h_S$ an adaptive rule can instead account for which clusters a given conditional mean can approach. We use the following decomposition. The two fixed uniform pieces have bounded densities and contribute amplitudes $O_h(r)$. Group all $i$ with $j<j_i$ into a single term at each resolution. Its amplitude is at most $C\sum_{i:j<j_i}q_i$, exponentially decreasing in $j$ beyond a fixed initial range. These components cost $O(\varepsilon^{-2})$. For $j\ge j_i$ use (\ref{searchrow}) separately with
\[
 b=b_{ij}=q_i\min(1,2^{L_{i+1}-j}).
\]
The density is bounded by $3q_i/\delta_{i+1}$, giving the asserted amplitude up to fixed factors, and the support is within $2r+\delta_i/2$ of $u+c_i$.
This is within $R_i/16$ even when $r$ is much smaller than the cluster. At fixed $u$ the neighborhoods are disjoint, and there are at most $j$ eligible indices. Thus the sum of the second moment multipliers in (\ref{searchrow}) is bounded, retaining the stage variance guarantee.

For the cost, the pilot and false continuation parts contribute at most $C\varepsilon^{-2}$ since
\[
 \sum_{j\ge1}j\{\eta_j+2^{-j}\log(j+2)\}<\infty,\qquad
 (r/R_i)^2\le 2^{-j}\quad(j\ge j_i).
\]
\textit{A common reference point for all stages.} The neighborhoods in (\ref{searchrow}) move as the bracket changes. Disjointness at a single stage alone does not control the total cost. To compare neighborhoods across stages, fix a realized search history and sum the conditional expected costs along it.

Even on a history with wrong decisions, the final threshold $z$ lies in every preceding bracket. Hence $|u-z|\le16s\le32r$. For eligible $i$ this is less than $R_i$, so $N_i(u)$ is contained in $\{|y-z-c_i|\le2R_i\}$. These latter sets are disjoint in $i$. Consequently integrating over a fresh $y$ and summing first over stages at each resolution bounds the conditional cost sum by
\[
 C\varepsilon^{-2}\max_i\sum_{j_i\le j\le J+O(1)} b_{ij}^2
 \le C'\varepsilon^{-2}(1+\max_{L_i\le J} A_i).
\]
Here and below the last inequality follows by summing up to $L_{i+1}$ and then a geometric tail. For $L_i>J$ use $Jq_i^2\le4 L_k q_k^2$ at the last $L_k\le J$, or a fixed constant before $L_1$. Taking expectations of the conditional cost sum gives the expected cost by the tower property. The fresh integration variable is independent of the history. No conditioning of an actual row on the final threshold is used.

\section{Value estimation at the selected threshold}\label{eval}
The second stage estimates $\E Y+G(z)$. The search has already controlled the error due to the choice of $z$. We can therefore hold $z$ fixed throughout the following argument. The main observation is that a given conditional mean lies in only a bounded number of the regions used to estimate the objective.

\subsection{Decomposition by distance from a center}

Use fresh rows conditional on the selected $z$. The affine terms and mean have cost $O(\varepsilon^{-2})$. For each centered component $g$ telescope with the factors
\[
 \phi_j(x)=R(|x|/s_j-1)-R(|x|/(2s_j)-1),\quad
 0\le j\le J_*,\qquad J_*=J+O(1).
\]
For $x=Y-z-c$ the initial subtracted ramp vanishes since $|x|\le2$.
The sum of $g(x)\phi_j(x)$ misses at most $2s_{J_*}$ times the Lipschitz constant. Choose $J_*$ to make the total bias at most $\varepsilon$. Support is $s_j\le|x|\le4s_j$ and the enlarged support has $s_j/2\le|x|\le 9s_j/2$.

The smooth bounds for a uniform component of mass $a$ and width $\delta$ have amplitude $Cs_j a\min(1,s_j/\delta)$. This follows from the formula for $g'$ and the almost-everywhere second derivative, which vanishes on the shell if $\delta<2s_j$.

For the centered infinite mixture the resulting amplitude is $Cs_jT(s_j)$. For the fixed rightmost component and the uniform component at zero in $h_S$ the multiplier of $s_j$ is $O_h(s_j)$. For either penalty and $j<j_i$, grouping all such clusters as before gives an exponentially decreasing multiplier up to fixed factors.

These fixed and grouped terms can use constant-$\rho$ rows with mean counts $\varepsilon^{-2}s_j^2 a_j$ for summable multiplier bounds $a_j$. Both summed variance and cost are then of orders at most $\varepsilon^2$ and $\varepsilon^{-2}$ respectively.

For the remaining pairs $(i,j)$, called \emph{fine pairs}, we have $j\ge j_i$. For these terms use multiplier $b_{ij}$ as above. For each $j$ the shells are disjoint in $i$. More importantly, for any $y,z$ the total number of enlarged shell hits over \emph{all} fine pairs $(i,j)$ is bounded by a constant. They lie inside disjoint $N_i(z)$, and at a fixed center the distances span only a bounded ratio for a hit. The same assertion holds for the single centered mixture.

\subsection{Preassignment}
For each $j$ combine all fine separated terms into one smooth function with multiplier $b_j=\max_{i:j\ge j_i}b_{ij}$, taking an empty maximum as zero. Disjoint support gives the derivative bounds, including the Lipschitz derivative by integrating its almost-everywhere derivative. Both penalties contain the separated clusters. For $h_C$, estimate the additional centered mixture on independent rows with $b_j=T(s_j)$.

In both cases $b_j\le C q_k$ for $L_k\le j<L_{k+1}$. For $i\ge k-1$ this follows by the ratio bound, and for earlier $i$ by the factor $2^{L_{i+1}-j}$. Use preassigned rows with $\rho=\eta_j$ and mean counts
\[
 n_j=\varepsilon^{-2}s_j^2 b_j^2 .
\]
The variance is $O(\varepsilon^2)$ by bounded enlarged overlap and summability of $\eta_j$. The cost is bounded by $C\varepsilon^{-2}\sum_{j\le J_*} b_j^2\log(j+2)$, giving the claimed preassigned order.

\subsection{Adaptive sampling}
For the additional centered mixture in $h_C$ use the same counts and the adaptive smooth row with $\rho=\eta_j$. The base cost is $C\varepsilon^{-2}\sum b_j^2$, and the additional cost on the enlarged support is at most $C\varepsilon^{-2}\sup_j b_j^2\log(j+2)=O(\varepsilon^{-2})$ by overlap and geometric decay of $q_k$ in $k$.

For separated clusters use (\ref{evalrow}) separately with mean counts $\varepsilon^{-2}s_j^2 b_{ij}^2$. The sum of the variance multipliers is bounded by overlap and $\sum_j j\eta_j<\infty$. The pilot and false continuation costs sum as in search. Disjoint neighborhoods bound the main cost by $C\varepsilon^{-2}\max_i\sum_{j\le J_*} b_{ij}^2$ where only fine terms are counted. The additional cost on the enlarged support is bounded by the same supremum argument as for the centered mixture. This proves all expected upper bounds at constant success probability.

\subsection{Coverage}
There are three errors to control. The search contributes at most $\varepsilon$ on its success event, the truncation bias is at most $\varepsilon$, and the sampling error is at most $\varepsilon$ with high constant probability by Chebyshev's inequality. Increase the common count multiplier to make the two failure probabilities small. Choose $\varepsilon$ small enough relative to $d$ for the combined error to be at most $d/2$.

Abort each run above a large constant times its uniform expected budget, losing a small constant probability by Markov's inequality. For preassignment all possible stages and final evaluation counts can be drawn beforehand and the whole list checked for overflow. Paying for stages beyond a return is covered by the deterministic stage sum. Take the median of $O(\log(1/\alpha))$ independent estimates and center an interval of width $d$ at that median. A binomial tail bound gives failure probability at most $\alpha$, and the sum of the individual caps is deterministic. This completes the upper bounds in Theorem~\ref{main}.

\section{Information from repeated visits to one label}\label{information}
The lower bounds begin with a single label. An adaptive procedure may stop visiting it in response to the observations. Lemma~\ref{adapt} bounds the information in the resulting stopped sample in terms of its expected size, following the approach of \cite{lee,adaptivity,price}. For a preassigned procedure we can condition on the number of visits. Lemma~\ref{block} then gives a more precise bound that identifies the range of counts informative about a given group of alternatives.

\subsection{A mixture of signed drifts} Set $\lambda_j=2^{-j}$ for integers $j\ge1$. On each informative label, choose independently a latent signed drift $\theta$ of magnitude $\lambda_j$ with fair sign and probability $w_j+b\Delta_j$ under hypothesis $b=0,1$. Put the remaining mass at zero. Observations are independent signs of conditional mean $\theta$, converted to bits, so $Y=(1+\theta)/2$. We use only finite index sets and $\sum w_j=1/4$, $0\le\Delta_j\le w_j/2$.

With $S_t$ the sum of the first $t$ signs, relative to fair signs put
\[
 H_j(t)=(1-\lambda_j^2)^{t/2}\cosh(S_t\operatorname{arctanh}\lambda_j),
 \qquad \mathcal L_b(t)=1+\sum_j(w_j+b\Delta_j)(H_j(t)-1).
\]
Here $H_j(t)$ averages the likelihoods for the two signs of the drift, and $\mathcal L_b(t)$ also averages over the drift magnitude. Write $P_b^T$ for the law of the stopped observations under hypothesis $b$. At a bounded stopping time $T$ these are the mixture likelihoods, and
\[
 \KL(P_0^T\Vert P_1^T)\le \E_f[(\mathcal L_1(T)-\mathcal L_0(T))^2/\mathcal L_1(T)],
 \qquad \mathcal L_1(T)\ge\tfrac12+\sum_j w_j H_j(T).
\]
The subscript $f$ denotes fair signs.

\subsection{A bound for adaptive stopping}

\begin{lemma}[Adaptive information]\label{adapt}
For positive coefficients $a_j$, let $S=\sum a_j^2$, $w_j=a_j^2/(4S)$ and $\Delta_j=D a_j/(S\lambda_j)$, subject to the stated constraints. The stopped divergence is at most $C D^2\E_f T/S$.
\end{lemma}
\begin{proof}
The natural time scale for detecting a drift of size $\lambda_j$ is proportional to $\lambda_j^{-2}$. We first bound the cumulative contribution of the time scales reached before stopping. We then control the likelihood contributions from the smaller drifts by cancellation.

\textit{A bound at dyadic times.} Write $C_t=\cosh(1.1S_t/\sqrt t)$ for $t>0$. Then
\[
 \E_f[T C_T]+\sum_{k\ge0}2^k\E_f[\ind_{\{T\ge2^k\}}C_{2^k}]
 \le C\E_f T
\]
with zero contribution at zero. Indeed set $g(u)=3u-2^{k+1}$ on $2^k\le u<2^{k+1}$, so $u\le g(u)\le2u$ with downward jumps of size $u$ at dyadic times above one. The conditional expectation of $g((t+1)-)C_{t+1}$ given $S_t=s$ is bounded using $\cosh x\le e^{x^2/2}$ by the left limit at $t+1$ of
\[
 g(u)e^{1.1^2(u-t)/(2u)}\cosh(1.1s/\sqrt u).
\]
For $t\ge1$ its derivative between jumps is bounded above by an absolute constant, because after removing the exponential it is at most $(3+1.1^2)\cosh x-x\sinh(x)/2$ with $x=1.1|s|/\sqrt u$. The jump pays the dyadic term. The initial step has bounded cost. Sum the conditional inequalities on $\{T>t\}$.

\textit{Decomposition of the likelihood.} Put $u_j=1/(4\lambda_j^2)$. The decomposition
\[
 \mathcal L_1(T)-\mathcal L_0(T)
 =\sum_{u_j\le T}\Delta_j H_j(T)
 -\sum_{u_j\le T}\Delta_j
 +\sum_{u_j>T}\Delta_j\{H_j(T)-1\}
\]
keeps the cancellation intact for drifts whose time scales have yet to be reached. Weighted Cauchy--Schwarz bounds the first contribution to the quotient expectation by
\[
 \sum_j\frac{\Delta_j^2}{w_j}\E_f[\ind_{\{T\ge u_j\}}H_j(T)]
 \le \frac{16D^2}{S}\sum_j u_j\E_f[\ind_{\{T\ge u_j\}} C_{u_j}].
\]
Use the likelihood martingale at $u_j$ and $\operatorname{arctanh}(\lambda_j)\le1.1\lambda_j$. The subtraction is at most $CD\sqrt{T/S}$ by geometric summation.

For $0<t<u_j$, the cosh series and $1-(1-\lambda_j^2)^{t/2}\le t\lambda_j^2$ give
\[
 |H_j(t)-1|\le C t\lambda_j^2\cosh(.55 S_t/\sqrt t).
\]
Since $\sum_{u_j>t}\lambda_j\le1/\sqrt t$ and $a_j\le\sqrt S$, the last squared term is bounded by $C D^2 t C_t/S$. Apply the potential inequality.
\end{proof}

\subsection{A bound for a prescribed number of visits}
A prescribed replication count $n$ may be too small to resolve the drifts in a block. At the other extreme, once the drift is well resolved, additional observations yield little information about its mixing probability. The next estimate quantifies both effects through the factor $\psi_m(n)$.

\begin{lemma}[Preassigned information localized in replication count]\label{block}
Take the $m$ indices $m\le j<2m$, $m\ge16$, and put
\[
 w_j=1/(4m),\qquad \Delta_j=D/(m a\lambda_j),\qquad a>0.
\]
For deterministic count $n\ge1$ the divergence is at most
\[
 \frac{C D^2 n}{m a^2\log(em)}\,\psi_m(n),\qquad
 \psi_m(n)=\min\{1,n/4^m,\,4^{3m}/n\}.
\]
For $m$ running over powers of four, $\sup_{n\ge1}\sum_m\psi_m(n)<\infty$.
\end{lemma}
\begin{proof}
Write $z_j=n4^{-j}$ and $H=\log(em)$. For $z_j\ge H/2$ use weighted Cauchy--Schwarz against $\sum w_j(H_j(n)+1)\le \mathcal L_1(n)$. The contribution is at most
\[
 C\sum_{z_j\ge H/2}\Delta_j^2/w_j\le C D^2 n/(m a^2 H)
\]
by geometric summation. For the remaining terms
\[
 \E_f(H_j(n)-1)^2=\tfrac12\{(1+\lambda_j^2)^n+(1-\lambda_j^2)^n\}-1
 \le C z_j^2 e^{z_j}.
\]
The $L^2$ triangle inequality gives norm at most
$C D\sqrt n\sqrt H e^{H/4}/(m a)$ since the square roots of $z_j$ halve at each step. Squaring suffices because $H^2e^{H/2}/m$ is bounded.

\textit{The two tails.} When $n<4^m$ all $z_j<1$ and the same norm estimate improves to $C D\sqrt n\sqrt{n/4^m}/(m a)$. For $n>4^{3m}$ apply weighted Cauchy--Schwarz to all terms for a bound $C D^2 4^{2m}/(m a^2)$. This proves both tails.

On the logarithmic count axis the intervals $[m,3m]$ for successive powers of four are disjoint. Outside these intervals the tails sum geometrically, which proves the last assertion.
\end{proof}

\section{Lower bounds for optimized values}\label{low}
There are two issues in using the information estimates. A perturbation must change the minimized objective, and in the preassigned case costs for distinct experiments must be charged without counting the same visits too many times.

\subsection{Fixing the minimizer under one hypothesis}
Fix a location $c=0$ or $c=c_i$ and threshold $t=1/2-c$. The informative law has symmetric drifts as above. A curvature mass $a$ within $[c-\lambda_j/4,c+\lambda_j/4]$ guarantees
\[
 \tfrac12\{h(c+\lambda_j/2)+h(c-\lambda_j/2)\}-h(c)
 =\tfrac12\int(\lambda_j/2-|v-c|)_+\,\mu(dv)\ge a\lambda_j/8.
\]
The mean term cancels.

The preceding identity compares the two objectives at the same threshold. Their minima could occur at different thresholds. It suffices to make $t$ a minimizer under the hypothesis with the larger value at $t$. To do so, include the informative law with fixed probability $\xi>0$ and fill the rest with a common mixture of deterministic means zero and one. The two anchor derivatives with respect to threshold have opposite signs and magnitudes bounded below by an absolute constant. Indeed $-t<-1/4$, $1-t>1/4$ and the zero component contributes mass $1/32$ on each side of zero. Since the informative derivative is bounded by one, choose for example $\xi=1/64$ and set the mixture to cancel the derivative for hypothesis one. Writing $G_b$ for the resulting penalty objective under hypothesis $b$, we obtain
\[
 \min_u G_1(u)-\min_u G_0(u)
 =G_1(t)-\min_u G_0(u)\ge G_1(t)-G_0(t).
\]
Thus the optimized gap is at least the informative gap times $\xi$.

For both penalties, at every $i\ge2$ the cluster at $c_{i-1}$ contains normalized mass $a=q_i/16$ on a centered interval of length $\delta_i$. Take $m=L_i/4$ and the block in Lemma~\ref{block}. For every index there, $\delta_i\le\lambda_j/2$. Set $D=32d/\xi$. The optimized gap is at least $4d$. Restrict to $L_i\le J$. Then $j\le J/2$, $q_i\ge64/L_i$ and $4D/(a\lambda_j)\le C J\sqrt d$, so all perturbations are admissible for sufficiently small $d$.

\subsection{Testing on finite populations}
We next turn the two mixture laws into a testing problem for procedures that may revisit labels. The population size must be common to all comparisons so that the free labels convey no information about which comparison is in force.

Realize the priors on a common population of $N$ equiprobable labels. Assign each branch and its mean independently for each label. For the finite set of comparisons at a given $d,\alpha$ choose the same $N$ large enough that the optimized empirical values differ from their population values by at most $d/4$ except with probability $\alpha/8$ for each hypothesis. This follows by the law of large numbers on the finite type sets and bounded integrands. On the intersection of the concentration and coverage events, the reported midpoint is within $d/4+d/2$ of the corresponding population value. The two values are separated by at least $4d$. Choosing the nearer one therefore gives a test with each error probability at most $\alpha+\alpha/8=9\alpha/8$. Binary data processing forces divergence at least $c_0\log(1/\alpha)$.

\subsection{One preassigned list across several experiments}
Under preassignment the random counts $n_l$ on labels $l$ have the same joint distribution in all comparisons, because labels, free draws and private randomness have the same law. Condition on these, and reveal the independent branch choices for the purpose of bounding information. Anchor observations contribute zero. The product rule and Lemma~\ref{block} imply
\[
 \E\sum_{l:n_l>0} n_l\psi_{L_i/4}(n_l)
 \ge c B\, L_i q_i^2\log(eL_i).
\]
For each realized count $n_l$, Lemma~\ref{block} gives $\sum_i\psi_{L_i/4}(n_l)\le C$. Summing the last display over $i$ therefore bounds its left side by $C\E\sum_l n_l$. Since $\log(eL_i)\asymp i$, the right side gives the required weighted sum. The family of hard laws can change with $i$ because the preassigned sampling list cannot change with it.

\subsection{Adaptive mixtures and interleaving}
An adaptive procedure may generate different count distributions under the different experiments. We therefore obtain a maximum by testing one block at a time. To obtain a sum, we must combine several blocks in a single experiment.

For adaptive sampling each individual block with constant coefficients $a_j=q_i/16$ in Lemma~\ref{adapt} gives $c B A_i$. For $h_C$ also use the union of these disjoint blocks at the single location zero, with $a_j=q_i/16$ on block $i$. The centered tail has at least that much mass in the required interval. The same perturbation ratios and gap estimate hold because $\sum_j\Delta_j a_j\lambda_j=D$. Thus $S$ is a constant multiple of the sum of the $A_i$ for $i\ge2$.

To justify the adaptive transcript bound, first truncate at a deterministic horizon. Reveal the common branch flags and condition on the random seed, free label draws and other labels' potential streams when computing the contribution of a single informative label. Its visit count is a bounded stopping time under this conditioning.

The transcript likelihood ratio factors into the stopped prefix ratios by independent label priors and cancellation of the scheduling rule. Under hypothesis zero take the expectation of each log ratio with its own external variables fixed. This gives precisely the stopped divergence in Lemma~\ref{adapt}. The fair expected count is at most twice the local prior-zero expected count since $\mathcal L_0\ge1/2$.

Summing and then increasing the horizon bounds the divergence by $CD^2$ times the worst expected cost divided by $S$. Equivalently apply the test at truncation with an arbitrary decision on overflow and let the overflow probability tend to zero. Combined with the testing requirement this proves the adaptive claims.

Finally, constant means $1/2$ and $1/2+2d$ with Bernoulli payoffs force cost $c B$ in either class by the same testing argument, covering the omitted first block.
This completes the proof of Theorem~\ref{main}.\hfill$\square$

\section{A necessary condition beyond the construction}\label{general}
The preceding proof uses the explicit construction only to locate sufficient curvature near the perturbations. We now replace each prescribed cluster mass by the actual curvature near a point $x$. For adaptive sampling the point must be chosen before the contributions of different scales are added. Under preassignment we can maximize over locations separately at each scale.

Let $h$ be any convex $1$-Lipschitz penalty with minimum $h(0)=0$, zero interval $[-l,r]$ and $l+r<1$. Put $\mu=h''$ on $(-1,1)$. For any nonempty compact $F\subset(r-1,1-l)$ define
\[
 m_j(x)=\mu([x-2^{-j},x+2^{-j}]\cap(-1,1)).
\]
\begin{theorem}[Order of location and summation]\label{necessary}
For all sufficiently small $d$, worst expected costs satisfy
\begin{align*}
 C_{\mathsf A}(h)&\ge c_{h,F} B\left(1+\sup_{x\in F}\sum_{j=1}^J m_j(x)^2\right),\\
 C_{\mathsf O}(h)&\ge c_{h,F} B\left(1+\sum_{j=1}^J \log(ej)\sup_{x\in F} m_j(x)^2\right).
\end{align*}
The same lower bounds hold for caps. For the two penalties of Theorem~\ref{main} these expressions give matching rates with $F=[-1/4,1/4]$.
\end{theorem}
\begin{proof}
\textit{Choosing an interior experiment.} For $x\in F$ select $t$ halfway between $\max(l,-x)$ and $\min(1-r,1-x)$. Compactness gives uniform positive margins from the two ends of $(l,1-r)$ and for $y=x+t$ from zero and one. The deterministic endpoints thus provide opposite threshold subgradients of magnitude bounded below by a fixed positive constant, since the residuals extend strictly beyond the zero interval.

The same anchor argument works with a fixed smaller $\xi$ and a chosen subgradient of the higher law, including at atoms. Choose a fixed $\sigma>0$ below both margins for $y$. Give each informative label observations $y+\sigma S$ for signs $S$ of the specified drift. They lie in $[0,1]$ and have the same information as the signs for this fixed comparison.

\textit{Selecting the scales.} Use blocks $L_i/4\le j<L_i/2$ for $L_i\le J$, omitting a fixed initial range so that $2^{-L_i}\le\sigma\lambda_j/2$ throughout. The Jensen gain is at least $\sigma\lambda_j m_{L_i}(x)/4$ by the triangular kernel formula. Discard block masses below $1/L_i$. This loses a bounded contribution even with the factor $\log(e L_i)$ since $\sum_i i/L_i<\infty$. With $D$ a sufficiently large constant times $d$ the ratios $4D/(a_j\lambda_j)$ on retained blocks are $O_{h,F}(J\sqrt d)$.

For adaptive sampling fix $x$ and apply Lemma~\ref{adapt} on the union with $a_j=m_{L_i}(x)$. For preassignment apply Lemma~\ref{block} separately at a maximizing $x$ for each block with $a=m_{L_i}(x)$. Such maxima exist by upper semicontinuity for closed intervals and finiteness of $\mu$. The common population and count argument still applies because the observation lists are chosen before any payoffs.

\textit{Recovering the full sum.} The tests use only the scales $L_i$, whereas the theorem sums over all $j$. To relate these expressions, group the indices from $L_i$ to $L_{i+1}-1$. Each group has at most $3L_i$ terms and the weights within it are comparable. Hence for any nonincreasing sequence of masses $v_j$,
\[
 \sum_{j=1}^J H(j)v_j^2\le C\left(1+\sum_{L_i\le J} L_i H(L_i)v_{L_i}^2\right)
\]
for $v_1\le2$ and $H(j)=1$ or $\log(ej)$. For the adaptive bound apply this inequality at each fixed $x$ before taking the supremum. For the preassigned bound apply it to $v_j=\sup_{x\in F}m_j(x)$. The constant term follows from constant laws.

In the constructed examples the individual block witnesses of Section~\ref{low} lie in $F$, and at the centered origin the blocks can all be used together. Combined with the upper bounds this proves matching orders.
\end{proof}

Uniform square summability at each location can coexist with a divergent sum of the largest squared masses. For $q_i=2^{1-i}$, the separated loss has bounded $\sup_{x\in F}\sum_{j\ge1}m_j(x)^2$ by the adaptive upper bound and Theorem~\ref{necessary}. Yet $\sum_j\sup_{x\in F} m_j(x)^2$ diverges, even without the logarithmic weight. In particular the two operations cannot be interchanged at bounded cost. Sufficiency of the displayed necessary conditions for arbitrary interior measures remains open. Constants deteriorate as $F$ approaches the accessible boundary.

\section{The remaining gap for preassignment}\label{preassigned}
For preassigned sampling, Theorem~\ref{necessary} suggests measuring complexity by a weighted sum of squared concentration values. We first show how close this quantity comes to the optimal cost. We then give the allocation argument responsible for the remaining factor.

Suppose the accessible curvature, after discarding the two inaccessible ends, is supported on a compact $F\subset(r-1,1-l)$. The restriction is legitimate because projection of thresholds to $[l,1-r]$ cannot increase the objective, and linear extension by the interior tangents beyond the accessible interval preserves this fact. Use $M$ for the concentration of this restricted measure. Put
\[
 P(J)=1+\sum_{j=1}^J\log(ej)\,M(2^{-j})^2.
\]
\begin{corollary}[Comparison with the general upper estimate]\label{gap}
For sufficiently small $d$,
\[
 c_h B P(J)\le C_{\mathsf O}(h)\le C_{\mathsf O}^{\rm cap}(h)
 \le C B P(J)\{1+\log\log(e^e J)\}.
\]
If $P(\lfloor\sqrt J\rfloor)\le\theta P(J)$ eventually for a fixed $\theta<1$, the last factor can be removed, with a constant that may depend on $h$. The same holds if
$\sum_{j\ge1}\log(ej)M(2^{-j})^2[\log\log(e^e j)]^{1+\eta}<\infty$
for some $\eta>0$.
\end{corollary}
\begin{proof}
Any nonempty interval of length $2^{-j}$ carrying positive restricted mass contains a point of $F$, so its mass is bounded by the largest $m_j(x)$ there. This proves the lower bound, with the baseline alone sufficient when the restricted measure vanishes.

We state the estimate proved in Section~\ref{app}. At dyadic block starts $m=2,4,8,\ldots$ through $J+O(1)$ set
\[
 W_m=m\log(em)\max\{m^{-3/5},M(\min(2,16\cdot2^{-m}))\}^2 .
\]
Epochs start at $N_1=2$ and $N_{k+1}$ is the first dyadic integer at least $N_k^{3/2}$. Write $E_k$ for the sum of $W_m$ at starts $N_k\le m<N_{k+1}$ within the cutoff. The upper estimate for $C_{\mathsf O}^{\rm cap}$ divided by $B$ is at most
$C[1+(\sum_k\sqrt{E_k})^2]$.
The artificial floor has summable square roots over dyadic blocks. Each remaining block for $m\ge16$ is charged to $m/2\le j\le m-4$ in $P$, using monotonicity. This yields $\sum E_k\le C P(J)$, with a bounded cutoff shift absorbed by monotonicity.

There are $O(1+\log\log(e^e J))$ epochs. Cauchy--Schwarz proves the general estimate.

For the contraction condition let $K$ be the last active epoch. For sufficiently large starts, $N_{k+2}\ge N_k^2$. Thus $E_k\le C P(N_{k+1})$ and successive backward steps of two indices contract this majorant by $\theta$ while above the fixed cutoff. Bound the last two epochs directly by $C P(J)$ and sum the geometric progression of square roots, absorbing the finitely many early epochs.

Under the second condition we obtain $\sum k^{1+\eta}E_k<\infty$ uniformly over cutoffs, because $\log\log(e^e j)$ is comparable to $k$ on the charged range for large $k$. Weighted Cauchy--Schwarz completes the proof.
\end{proof}

For example, suppose $M(2^{-j})\asymp j^{-\beta}$ for some $\beta>0$. The corollary gives
\[
 \frac{C_{\mathsf O}(h)}{B}\asymp
 \begin{cases}
 J^{1-2\beta}\log(eJ),&0<\beta<1/2,\\
 [\log(eJ)]^2,&\beta=1/2,\\
 1,&\beta>1/2.
 \end{cases}
\]
The same orders hold for the capped cost. Indeed, for $\beta<1/2$ the contribution through $\sqrt J$ is negligible. At $\beta=1/2$, comparison with $\sum_{j\le J}\log(ej)/j$ shows that the terms above $\sqrt J$ contribute at least a fixed fraction of $P(J)$. For $\beta>1/2$ the weighted series converges. These comparisons allow the maximizing interval to move with the scale.

\subsection{A bound by groups of scales}\label{app}
The proof has two distinct uses for a quantile grid. A random shift gives an unbiased estimate of a curvature integral at a single scale. A second, deterministic grid bounds the number of scales at which the same conditional mean can contribute. Only the first grid enters the estimator.

\textit{Threshold search.} Work with the restricted curvature $\mu$ and the widths and groups defined in its proof. The search argument applies to a nonsmooth convex function as well. In that case the proxy lies between $G'_+(u)$ and $G'_-(u+s)$ by the endpoint values of the ramp. Use $G'_-(v+r)$ and $-G'_+(v-r)$ for the outward derivatives. The loss and return arguments use only these inequalities, including when a minimizer is an endpoint. The global allocation gives search cost at most $C\varepsilon^{-2}(1+\sum_k E_k)$ by grouping the squared amplitudes on $m\le j<2m$.

\textit{Evaluation by distance from a knot.} Write the penalty as an affine function plus the integral of $(x-v)_+$ against $\mu(dv)$. For $x=Y-z-v$ telescope with
\[
 F_j(x)=x\{R(x/s_j-1)-R(x/(2s_j)-1)\}.
\]
The missing integral is bounded by $4s_{J_*}$ since $x\le2$ and $\mu$ has mass at most two. The first two scales cost $O(\varepsilon^{-2})$ in total. For $m\le j<2m$ write
\[
 \tau_m=m^{-3/5},\qquad w_m=\max\{\tau_m,M(\min(2,16\cdot2^{-m}))\}.
\]
Partition the line into half-open bins of length $s_j/32$ and split the integral according as the bin of $v$ has mass at least $\tau_m$ or less. Call these parts heavy and light.

For each part the integrated function of $Y$ has the smooth bounds of Section~\ref{tools} with amplitude $Cs_j b$, where $b=w_m$ or $\tau_m$ respectively. Indeed the shell meets a bounded number of bins and the total contributing mass is at most $w_m$. Differentiate under the integral for the first derivative and integrate the bounded almost-everywhere second derivatives for the Lipschitz bound.

\textit{Random quadrature within a block.} The preceding amplitude bounds alone need not control the sum of variances over a block. For both parts we use a random quadrature rule to control the sum of hit probabilities. Complete $\mu/2$ to a probability with an atom at 5, take its generalized quantiles at $(l+U)/n$, $0\le l<n$, for a common uniform shift $U$ per row, and discard dummy marks. Give each real mark weight $2/n$. This is unbiased for integration against $\mu$. Restrict to the designated bins and use the smooth estimator conditional on the marks.

Take $n=\lceil1/b\rceil$. A set that is an interval of mass $v_0$ contains at most $nv_0/2+2$ real marks by the interval property of the quantile preimage, counting repeated marks separately. Hence the same smooth bounds hold for every shift, using the interval count on the whole shell for heavy marks and per bin for light marks.

The enlarged support can be hit only if some retained mark $v$ satisfies
\begin{equation}\label{hit}
s_j/2\le Y-z-v\le 9s_j/2.
\end{equation}
Now let $p_j$ denote the actual probability of a hit in (\ref{hit}) by a retained mark for the part in use. At each fixed $Y$ the mark intervals in (\ref{hit}) have bounded overlap within the block and their union has mass at most $w_m$. Bounding hit probability by expected count gives
\[
 \sum_{m\le j<2m}p_j\le C w_m/b.
\]
Use independent shifts in distinct rows. The smooth row count is independent of the chosen marks and of $z$, so this construction respects preassignment.

\textit{A deterministic grid across blocks.} For the group starting at $N=N_k$ take a separate deterministic quantile grid with $\lceil8N^{9/10}\rceil$ midpoints. Each heavy bin has a real grid point because $\tau_m\ge N^{-9/10}$ and its preimage length is at least $\tau_m/2$. Any heavy hit gives a deterministic grid point $v'$ with
\[
 (15/32)s_j\le Y-z-v'\le(145/32)s_j .
\]
Call $j$ exceptional if two distinct grid points have distance in $[s_j/4,5s_j]$. Two heavy hits separated by at least five indices force the earlier index to be exceptional, since $15/32-(145/32)2^{-5}>1/4$. Thus over all ordinary heavy indices of this group $\sum p_j\le5$. This is a pointwise restriction on possible hits, independent of how the shifts are coupled.

With $n_0$ distinct grid points, each exceptional pair contains a consecutive gap between $s_j/(4n_0)$ and $5s_j$. Each gap witnesses at most $C\log(e n_0)$ indices. There are at most $C N^{9/10}\log(eN)$ exceptional indices, hence at most $C m^{9/10}\log(em)$ in a block.

\textit{Allocation of variance.} For a collection with $\sum_j(p_j+\eta_j)\le P_0$, assign independent Poisson means $D s_j^2 b^2 P_0/v$ for variance allowance $v$ and a sufficiently large fixed $D$. Preassigned smooth rows with $\rho=\eta_j$ give variance at most $v$ and cost at most $C P_0\sum_j b^2\log(j+2)/v$. The bounds on $P_0$ above are deterministic.

For ordinary heavy indices the cost numerator in group $k$ is at most $C E_k$. For exceptional heavy indices in each block it is at most $C m^{-1/10}\log(em)W_m$. For light indices in each block it is at most
\[
 C m\tau_m w_m\log(em)\le C m^{-1/10}\sqrt{\log(em)}\sqrt{W_m}.
\]
The square roots of the exceptional numerators sum to at most $C(\sum_m W_m)^{1/2}$ by Cauchy--Schwarz on dyadic $m$. Those of the light numerators sum to at most $C(\sum_m W_m)^{1/4}$ by bounding each $W_m$ by the total. To see how the costs combine, write $K_a/v_a$ for the cost bound for collection $a$ when its variance allowance is $v_a$. Assigning $v_a=\varepsilon^2\sqrt{K_a}/\sum_b\sqrt{K_b}$ to the nonzero collections gives total cost at most $\varepsilon^{-2}(\sum_a\sqrt{K_a})^2$. Summing costs, truncating and amplifying as before proves the claimed upper estimate.

\section{A consequence for unbiased estimation}\label{coin}
We return to the two penalties of Theorem~\ref{main}. Does the advantage of adaptive sampling arise from having to find a reference level? We can remove the search altogether by setting the threshold to $1/2$. The same distinction then appears in the following question about a single coin. Given a coin of unknown bias $y$, when can one estimate a prescribed function of $y$ without bias while keeping both the expected number of flips and the second moment uniformly bounded? This question arises naturally in randomized multilevel estimation \cite{blanchet,syed}.

\begin{proposition}\label{fixed}
For the two penalties of Theorem~\ref{main}, the same cost table holds for estimating $\E f(Y)$, where $f(y)=y+h(y-1/2)$. Given independent flips of a coin of unknown mean $y$, consider a randomized procedure returning a real variable $U$ after $T$ flips with
\[
 \E_y U=f(y),\qquad \sup_{0\le y\le1}\E_y U^2<\infty,\qquad
 \sup_{0\le y\le1}\E_y T<\infty .
\]
With adaptive stopping, such a procedure exists for $h_S$ exactly when $\sup_i A_i<\infty$ and for $h_C$ exactly when $\sum_i A_i<\infty$. With $T$ drawn using only private randomness before sampling, it exists for either penalty exactly when $\sum_i iA_i<\infty$.
\end{proposition}
\begin{proof}
\textit{Fixed threshold.} Use Section~\ref{eval} at $z=1/2$ for the upper bounds. For the lower bounds at a point $c$ used in Section~\ref{low}, give a label the observations $1/2+c+S/4$ for signs $S$ of the specified drift. These are in $[0,1]$. The residual is $c+\theta/4$. The same curvature masses lie within $\lambda_j/8$ of $c$ for the tested indices since $j<L_i/2$ and the cluster width is $\delta_i$. The Jensen gain is at least $a\lambda_j/16$. No anchors are necessary. The information calculations apply unchanged with a constant adjustment to $D$. The baseline follows by testing two constant means near $1/2$ since $f'(1/2)=1$.

\textit{Necessity.} Suppose the coin procedure exists. At a fresh label compare each observation $X$ with an independent uniform variable $W$ on $[0,1]$. Conditional on the label, the bits $\ind_{\{W\le X\}}$ are independent with success probability $Y$. The procedure therefore returns a variable of conditional mean $f(Y)$ and uniformly bounded second moment. Averaging $O(d^{-2})$ independent copies gives the required width at constant confidence by Chebyshev's inequality. The expected cost is $O(d^{-2})$ uniformly over the law of $Y$. If the coin procedure prescribes its count in advance, all counts for the independent copies can likewise be drawn in advance. The fixed-threshold lower bounds now imply the respective necessary conditions.

\textit{Sufficiency.} Fix $y$ throughout. Use the estimates of Section~\ref{eval} without a terminal cutoff, setting the allocation parameter $\varepsilon$ to one. Every row now draws fresh flips from the same coin. The affine part is estimated directly.

Independent Poisson counts for all terms can be drawn by drawing their total and then assigning indices according to normalized intensities. The total intensity is finite since at index $j$ there are at most $j+O(1)$ terms with bounded multipliers and a factor $4^{-j}$. Sampling indices is free in the known-function model. In the preassigned case all random inner depths are also drawn before the first flip.

Finiteness of the number of active rows alone does not bound the expected number of flips, since a row at a fine scale may be expensive. We verify the moment and work requirements separately.

The squared-error bounds in Section~\ref{eval} concern sums of variances and hold pointwise in $y$. For example the adaptive fine separated contributions are bounded by a constant times the sum of enlarged shell indicators plus $\sum_j j\eta_j$. Thus the independent centered series converges in $L^2$ with uniformly bounded variance. The means telescope to $f(y)$ including the affine part, since the omitted deterministic bias tends to zero. The resulting limit agrees almost surely with the finite random sum because only finitely many counts are nonzero.

The pointwise cost estimates in the same section are uniform over all cutoffs under the respective stated conditions. Monotone convergence bounds the expected total number of flips. This proves sufficiency.
\end{proof}

At $q_i=2^{1-i}$ the separated function admits the adaptive unbiased procedure, but no preassigned one. The centered function admits neither. The output requirement permits signed and unbounded estimates, so this assertion concerns a different problem from simulating a Bernoulli output.

\section{Discussion}
A curvature profile answers a question at each resolution separately. How much can the slope change over a given distance? Theorem~\ref{main} shows what is lost when the locations of these changes are discarded. If a preliminary sample identifies a single relevant region, the largest regional cost can determine the total cost. If many scales contribute near the same point, their costs can accumulate. Proposition~\ref{fixed} shows that this distinction persists even for an estimator based on repeated flips of one coin.

For general penalties, a sharp converse to Theorem~\ref{necessary} would require an adaptive procedure that localizes nested clusters with no predetermined separation. The proof here uses disjoint neighborhoods in an essential way. For preassignment the remaining factor in Corollary~\ref{gap} comes from combining different groups of scales. Whether it can be removed for arbitrary interior curvature is open. Curvature approaching the ends of the accessible interval raises an additional question, since observations near a boundary can have very small conditional variance.

\begin{funding}
This work was partly supported by the University of Economics Ho Chi Minh City, Vietnam. The funder had no role in the design of the study, the mathematical analysis, or the decision to submit the manuscript.
\end{funding}

\section*{Statement on AI use}
I used ChatGPT and Claude in the preparation of this submission. I used them to write and run code for numerical checks of selected calculations, to search the literature, to compare the results with related preprints, and to check references. They drafted portions of the manuscript, helped prepare the LaTeX source, and assisted with the writings of materials. I take full responsibility for the mathematical contents, references, and final text.


\begin{thebibliography}{9}
\bibitem{blanchet}
Blanchet, J. H. and Glynn, P. W. (2015).
Unbiased Monte Carlo for optimization and functions of expectations via multilevel randomization.
In \emph{Proceedings of the 2015 Winter Simulation Conference} 3656--3667.
\bibitem{crepey}
Cr\'epey, S., Frikha, N. and Louzi, A. (2025).
A multilevel stochastic approximation algorithm for value-at-risk and expected shortfall estimation.
\emph{Finance Stoch.} \textbf{29} 1015--1074.
\bibitem{adaptivity}
Dewasurendra, P. (2026).
When Does Adaptivity Help Nested Monte Carlo? Sharp Rates for Convex and Lipschitz Functions.
Preprint, December 27. DOI 10.5281/zenodo.25687000.
\bibitem{price}
Dewasurendra, P. (2026).
The Price of a Kink: Optimal Estimation of Nested Expectations.
Preprint, December 29. DOI 10.5281/zenodo.25747611.
\bibitem{giles}
Giles, M. B. and Haji-Ali, A.-L. (2019).
Multilevel nested simulation for efficient risk estimation.
\emph{SIAM/ASA J. Uncertain. Quantif.} \textbf{7} 497--525.
\bibitem{lee}
Lee, J. C. H. and Valiant, P. (2021).
Uncertainty about uncertainty: Optimal adaptive algorithms for estimating mixtures of unknown coins.
In \emph{Proceedings of the 2021 ACM--SIAM Symposium on Discrete Algorithms} 414--433.
\bibitem{syed}
Syed, Y. and Wang, G. (2023).
Optimal randomized multilevel Monte Carlo for repeatedly nested expectations.
\emph{Proc. Mach. Learn. Res.} \textbf{202} 33343--33364.
\bibitem{bandit}
Wang, Y., Baharav, T., Han, Y., Jiao, J. and Tse, D. (2022).
Beyond the best: Distribution functional estimation in infinite-armed bandits.
\emph{Adv. Neural Inf. Process. Syst.} \textbf{35} 9262--9273.
\end{thebibliography}
\end{document}